\documentclass[reqno, 12pt]{amsart}
\usepackage{dsfont}
\usepackage{tikz}
\usepackage{amssymb}
\usepackage{mathrsfs}
\usepackage{enumitem}
\usepackage{comment}
\usepackage[backend=biber, style=alphabetic, url=false]{biblatex}
\usepackage[pdfstartview=FitH, pdfborder={0 0 0}, colorlinks=true, citecolor=blue, linkcolor=blue]{hyperref}
\usepackage{aliascnt}%must load AFTER hyerref
\theoremstyle{plain}
\newtheorem{theorem}{Theorem}[section]

\newaliascnt{conjecture}{theorem}

\aliascntresetthe{conjecture}

\newaliascnt{corollary}{theorem}

\aliascntresetthe{corollary}

\newaliascnt{lemma}{theorem}
\newtheorem{lemma}[lemma]{Lemma}
\aliascntresetthe{lemma}

\newaliascnt{fact}{theorem}

\aliascntresetthe{fact}

\newaliascnt{claim}{theorem}

\aliascntresetthe{claim}

\newaliascnt{proposition}{theorem}
\newtheorem{proposition}[proposition]{Proposition}
\aliascntresetthe{proposition}

\theoremstyle{definition}

\newaliascnt{definition}{theorem}

\aliascntresetthe{definition}

\newaliascnt{example}{theorem}

\aliascntresetthe{example}

\theoremstyle{remark}

\newaliascnt{remark}{theorem}

\aliascntresetthe{remark}

\numberwithin{equation}{section}

\DeclareMathOperator{\inj}{inj}
\DeclareMathOperator{\Gr}{Gr}
\DeclareMathOperator{\Ad}{Ad}
\DeclareMathOperator{\Span}{span}
\newcommand{\R}{\mathbb R}
\newcommand{\HH}{\mathbb H}
\newcommand{\ii}{\mathrm i}
\hypersetup{urlcolor=blue,pdftitle={A counterexample to the Klingenberg--Sakai conjecture on S2 x S3}}

\begin{document}
\title[Pinched collapse on $S^2\times S^3$]{A counterexample to the Klingenberg--Sakai conjecture}
\author[J.~Ge]{Jian Ge}
\address[Ge]{School of Mathematical Sciences, Laboratory of Mathematics and Complex Systems, Beijing Normal University, Beijing 100875, P. R. China.}
\email{jge@bnu.edu.cn}
\thanks{JG is partially supported by the NSFC (No. 12371049) and the Fundamental Research Funds for the Central Universities.}

\author[Z.~Jiang]{Zuohai Jiang}
\address[Jiang]{School of Mathematics and Statistics, Guangxi Normal University, Guilin 541006, P.R. China}
\email{jiangzuohai08@163.com}
\thanks{ZHJ is partially supported by the NSFC (No. 12561009).}

\author[C.~Qian]{Chao Qian}
\address[Qian]{School of Mathematics and Statistics, Beijing Institute of Technology, Beijing 100081, P.R. China}
\email{6120150035@bit.edu.cn}
\thanks{CQ is partially supported by the NSFC (No. 12371048).}

\author[Wilderich Tuschmann]{Wilderich Tuschmann}
\address[Tuschmann]{Karlsruhe Institute of Technology, Karlsruhe 76131, Germany}
\email{wilderich.tuschmann@kit.edu}

\begin{abstract}
	We disprove the Klingenberg--Sakai conjecture by constructing uniformly positively pinched metrics on \(S^2\times S^3\) that collapse
	to a four-dimensional space. 
\end{abstract}
\maketitle

\section{Introduction}\label{sec:main}

Let \((M,g)\) be a closed and simply connected Riemannian \(n\)-manifold with \(0<\delta\leq\sec_g\leq1\).
In even dimensions Klingenberg \cite{Kl} proved \(\inj(M,g)\geq\pi\).
Burago and Toponogov \cite{BT} proved a positive lower bound in dimension
three. In odd dimensions Abresch and Meyer \cite{AM} obtained the bound
\(\pi\) for \(\delta\geq1/4-\varepsilon\) with some universal \(\varepsilon>0\).
Klingenberg and Sakai \cite{KS} conjectured that \(\inj(M,g)\geq i_0(M,\delta)>0\)
for every fixed \(\delta>0\).

In odd dimensions Fang and Rong \cite{FR} proved the uniform bound
\(\inj(M,g)\geq i_0(\dim M,\delta)>0\) when \(b_2(M)=0\), or equivalently
when \(\pi_2(M)\) is finite. Under this topological assumption, Petrunin
and Tuschmann \cite[Theorems~0.3 and~0.4]{PT} independently obtained
the bound in all dimensions, even under the weaker curvature conditions
\(\operatorname{Ric}_g\geq\delta g\) and \(\sec_g\leq1\). Thus any counterexample
must have dimension at least five and positive second Betti number.

As Berger spheres collapse, their pinching constants tend to zero
\cite[p.~644]{AM}. Varying the circle subgroup in the Aloff--Wallach
construction gives collapse with uniform positive pinching
\cite[\S2.8]{PRT}, but the topology changes \cite[Lemma~3.3]{AW}.
Can one keep both the pinching bound and the manifold fixed?

In 1999 Petrunin, Rong and Tuschmann \cite{PRT} reformulated the
conjecture. Under uniform positive pinching, no sequence of metrics
on \(M\) should have a Gromov--Hausdorff limit of lower dimension.
Their Stable Collapse Theorem excludes such a limit if, after identifying
the manifolds by homeomorphisms, the distance functions converge on
\(M\times M\) to a continuous pseudometric. Their Continuous Collapse
Theorem excludes it for continuous one-parameter families.
Thus any counterexample must collapse without a stable subsequence.

We construct such a sequence on \(M=S^2\times S^3\), where
\(\pi_2(M)\cong\mathbb Z\). The key to our
calculation is Fang and Wu's second variation formula when they construct 
positive sectional curvature on $S^2\times S^2$ \cite[(3)]{FW}.
We shrink the fibers of a circle bundle over \(S^2\times S^2\) to amplify
the positive term while keeping the loss from moving the plane bounded.

\begin{theorem}\label{thm:collapse}
	There exist a constant \(\delta>0\), a sequence of smooth metrics \(g_n\)
	on \(M=S^2\times S^3\) and a compact four-dimensional metric space \(X\) such that
	\begin{equation*}
		\delta\leq\sec_{g_n}\leq 1,\qquad \inj(M,g_n)\longrightarrow 0,\qquad
		(M,g_n)\xrightarrow{\mathrm{GH}}X.
	\end{equation*}
\end{theorem}

Yau \cite{Yau} asked whether \(\delta\) and the homotopy type of \(M\)
alone determine a positive lower bound for \(\inj(M,g)\) (see Tuschmann
\cite[Remark~3.3, p.~180]{Tu}). \autoref{thm:collapse} gives a negative
answer even on the fixed manifold \(S^2\times S^3\).

The construction exploits two limits of the same sequence of circles.
Let \(T^2=R\times L\) act isometrically and locally freely on a closed Riemannian
manifold \(E\). Let \(A,B\) generate \(R,L\), respectively, and assume that \(R\)
and the circles \(D_n(t)=L_tR_{4nt}\) act freely. Then
\begin{equation*}
	\Span(4nA+B)\longrightarrow\Span(A),\qquad
	D_n\xrightarrow{\mathrm{Hausdorff}}T^2.
\end{equation*}
The Lie algebras control curvature. Since \(A+B/(4n)\to A\) smoothly,
O'Neill's formula gives uniform positive pinching on \(E/D_n\) for large \(n\)
if \(E/R\) is positively curved. The Hausdorff convergence of the subgroups
explains the collapse \({E/D_n\xrightarrow{\mathrm{GH}}E/T^2}\). With \(R\)
vertical, \(D_n\) meets each horizontal circle in \(4n\) equally spaced points.
\begin{center}
	\begin{tikzpicture}[x=1.72cm,y=1.72cm,font=\footnotesize]
		\foreach \n [count=\p from 0] in {1,2,4}{
		\begin{scope}[xshift={\p*2.85cm}]
		\pgfmathtruncatemacro{\last}{4*\n-1}
		\foreach \m in {0,...,\last}
		\draw[line width=.43pt] ({\m/(4*\n)},0)--({(\m+1)/(4*\n)},1);
		\draw[black!55,line width=.35pt] (0,0) rectangle (1,1);
		\node[below] at (.5,0) {\(D_{\n}\)};
		\end{scope}
		}
	\end{tikzpicture}
\end{center}

We take \(E=S^3\times S^3\). An explicit change of coordinates conjugates
each \(D_n\)-action to the Hopf action on the first factor. Hence every
quotient is diffeomorphic to \(S^2\times S^3\) (\autoref{sec:quotients}).
The main task is to construct an \(L\)-invariant positively curved metric
on the circle bundle \(P=E/R\to S^2\times S^2\). Following Fang and Wu \cite[Lemma~1.1 and (4)]{FW}, we
show that the flat planes of a Cheeger deformation form a nondegenerate
critical submanifold (\autoref{sec:flats}) and use the linearized curvature
on each flat to choose a quadratic correction. For fibers of length
comparable to \(r\), the gain in the second variation is of order
\(r^{-2}\) and the loss is \(O(1)\) (\autoref{sec:variation}).
\autoref{sec:mode} gives the explicit \(L\)-invariant perturbation.

\section{The quotient construction}\label{sec:quotients}

Identify \(S^3\) with the unit quaternions and write \(I(t)=e^{it}\),
\(J(t)=e^{jt}\) for the standard units \(i,j,k=ij\). On \(E=S^3\times S^3\) set
\begin{equation*}
	R_t(u,v)=(uI(t),vI(-3t)),\qquad L_t(u,v)=(J(t)u,J(t)v).
\end{equation*}
These actions commute and \(R\) acts freely. Their generators \(A,B\) are everywhere
independent since their component lengths in the round product are \((1,3)\) and
\((1,1)\), respectively. Write \(p_R:E\to P=E/R\).

\begin{proposition}\label{prop:input}
	The manifold \(P\) admits an \(L\)-invariant metric of positive sectional curvature.
\end{proposition}

We defer the proof to Sections~\ref{sec:flats}--\ref{sec:mode}. First we show
that the quotients all have the required diffeomorphism type.

\begin{lemma}\label{lem:coordinates}
	For each positive integer \(n\) the circle \(D_n(t)=L_tR_{4nt}\) acts freely on \(E\)
	and \(E/D_n\) is diffeomorphic to \(S^2\times S^3\).
\end{lemma}
\begin{proof}
	Conjugate the left axis to \(i\) by a fixed left translation.
	With \(z=I(t)\) the action becomes
	\begin{equation*}
		(x,y)\longmapsto (zxz^{4n},zyz^{-12n}).
	\end{equation*}
	Write \([a,b]=(a+bj)/\sqrt{|a|^2+|b|^2}\) for a nonzero pair in \((\R+\R i)^2\).
	To absorb the factor \(z^{-12n}\) in the second coordinate, put
	\begin{equation*}
		F(a+bj)=[\bar a^3,\bar b^3],\qquad w=yF(x)^{-1}.
	\end{equation*}
	Since \(jz=\bar z j\), we have \(F(zxz^{4n})=z^{-3}F(x)z^{-12n}\).
	Thus \(w=c+dj\) transforms as \(zwz^3=z^4c+z^{-2}dj\).
	These weights explain the choice of \(4n\). Both \(\bar c^n\) and \(d^{2n}\)
	have weight \(-4n\), so
	\begin{equation*}
		X=x[\bar c^n,d^{2n}],\qquad W=X^{-1}wF(X)
	\end{equation*}
	transform as \((zX,W)\), using \(F(zX)=z^{-3}F(X)\).
	Conversely, recover \(w=XWF(X)^{-1}=c+dj\), then
	\(x=X[\bar c^n,d^{2n}]^{-1}\) and \(y=wF(x)\). Neither denominator
	vanishes, so the inverse is smooth.
	The resulting Hopf action is free with quotient map \((X^{-1}iX,W)\).
\end{proof}

\begin{proof}[Proof of \autoref{thm:collapse}]
	Fix \(g\) as in \autoref{prop:input}.
	For the round product \(h_0\) on \(E\), put \(\eta=h_0(A,\cdot)/10\).
	Then \(\eta(A)=1\), so \(\widehat g=p_R^*g+\eta^2\) makes \(p_R\) a Riemannian
	submersion. Both circles act isometrically. By \autoref{lem:coordinates} the quotient
	by \(D_n\) defines a metric \(h_n\) on \(M\).

	Let \(\alpha_t\) be dual to \((A+tB)/|A+tB|_{\widehat g}\).
	For an orthonormal pair \(U,W\) in \(\ker\alpha_t\), define
	\begin{equation*}
		F_t(U,W)=\sec_{\widehat g}(U,W)+\tfrac34\,d\alpha_t(U,W)^2.
	\end{equation*}
	By O'Neill's formula \cite{Oneill}, \(F_0\) and \(F_{1/(4n)}\) give the projected
	curvatures for \(g\) and \(h_n\), since the vertical bracket has norm
	\(|d\alpha_t(U,W)|\). By continuity and compactness of the frame bundle,
	\(F_0>0\) gives \(0<c\leq\sec_{h_n}\leq C\) for all large \(n\).

	On \(E/D_n\) the projected Killing fields satisfy \(4n\bar A=-\bar B\), and \(\bar A\)
	is nowhere zero by independence of \(A,B\). Since \(R_\pi=L_\pi=D_n(\pi)\) on \(E\),
	the projected \(R\)-flow returns at time \(\pi\). Every orbit thus has diameter at most
	\begin{equation*}
		\tfrac{\pi}{2}\max_M|\bar A|_{h_n}
		\leq \frac{\pi}{8n}\max_E |B|_{\widehat g}.
	\end{equation*}
	At a minimum of \(|\bar A|\) the orbit is a geodesic, since
	\(\nabla_{\bar A}\bar A=-\tfrac12\operatorname{grad}|\bar A|^2\).
	Following it in opposite directions for time \(\pi/2\) gives the same
	bound for \(\inj(M,h_n)\).

	Since \(RD_n=T^2\), these orbits are the fibers of \(E/D_n\to E/T^2\).
	The distance between the images of \(x,y\) is \(\min_t d_{h_n}(x,R_t y)\).
	Hence the distortion of the projection is at most the largest orbit diameter. Thus \((M,h_n)\) converges to
	\((E,\widehat g)/T^2\), a compact four-dimensional orbifold by local freeness.
	Discarding finitely many terms, take \(g_n=C h_n\), \(\delta=c/C\) and
	\(X=(E,C\widehat g)/T^2\).
\end{proof}

\section{The flat planes}\label{sec:flats}

We represent \(P\) as the quotient of \(S^3\times S^3\times S^1\) by the relation
\begin{equation}\label{eq:gauge}
	(q_1,q_2,z)\sim(q_1 I(\sigma),q_2 I(\tau),e^{-\ii(3\sigma+\tau)}z),\qquad z=e^{\ii\varphi}.
\end{equation}
Here \([q_1,q_2,z]\) represents \([q_1,q_2I(\varphi)]_R\in P\). The projection
\(\pi:P\to S^2\times S^2\) sends it to \((p,q)=(-q_1iq_1^{-1},-q_2iq_2^{-1})\).
The principal field is \(V=\partial_\varphi\). For the quotient \(g_\circ\) of the unit round product,
represent \(\xi\in T_{[u,v]_R}P\) by its horizontal lift \((au,bv)\), abbreviated
\((a,b)\in(\operatorname{Im}\HH)^2\). Then
\begin{equation*}
	p\cdot a=3q\cdot b,\qquad \nu(\xi):=g_\circ(V,\xi)=-q\cdot b,\qquad K^*\xi=a+b,
\end{equation*}
where \(K\) is the infinitesimal diagonal left action and \(K^*\) its adjoint.

Give \(P\) the quotient metric \(g_r\) from three unit round three-spheres and a
circle of radius \(r\) via
\begin{equation}\label{eq:submersion}
	(u,v,w,e^{\ii\varphi})\longmapsto[w^{-1}u,w^{-1}vI(-\varphi)]_R.
\end{equation}
The fibers are joint orbits of \(R\), diagonal left translation on the three spheres
and \((v,\varphi)\mapsto(vI(t),\varphi+t)\). Right translation on the third sphere
induces diagonal left isometries. Rotation of the last factor induces the
flow of \(-V\), so \(V\) is Killing. Put \(C_r=1+KK^*+r^{-2}V\otimes\nu\).
At \(w=1,\varphi=0\) the horizontal lift of \(C_r\xi\) is
\((au,bv,-(a+b),-r^{-2}\nu(\xi))\). Its squared length is
\(g_\circ(C_r\xi,\xi)\), so by polarization
\begin{equation}\label{eq:inverse}
	g_r=g_\circ(C_r^{-1}\cdot,\cdot),\qquad
	g_r^{-1}=g_\infty^{-1}+r^{-2}V\otimes V,
\end{equation}
where \(g_\infty\) omits the \(r^{-2}\) term in \(C_r\).
Fix an auxiliary metric on \(\Gr_2(TP)\) for all normal estimates.
For \(\Pi\in\Gr_2(TP)\) with \(g_\circ\)-orthonormal basis
\(\xi=(a,b),\eta=(c,d)\), consider the curvature numerator
\begin{equation*}
	E_r(\Pi)=R_{g_r}(C_r\xi,C_r\eta,C_r\eta,C_r\xi).
\end{equation*}
Since \(C_r\) is invertible this tests all planes. By \eqref{eq:submersion} and O'Neill's formula,
\begin{equation}\label{eq:squares}
	E_r\geq |a\times c|^2+|b\times d|^2+|(a+b)\times(c+d)|^2.
\end{equation}

\begin{lemma}\label{lem:zeros}
	The zero set of \(E_r\) is the smooth compact submanifold
	\begin{equation*}
		\mathcal Z=\{\Span((N,0),(0,N)):\ |N|=1,\ N\perp p,q\}.
	\end{equation*}
	The normal Hessian of \(E_r\) along \(\mathcal Z\) is uniformly positive in \(r\).
\end{lemma}
\begin{proof}
	The first two cross products in \eqref{eq:squares} vanish exactly on sums of
	lines in separate factors. The third identifies the lines, and horizontality
	gives \(N\perp p,q\). Varying \(p,q\) independently along \(N\) shows that
	the two constraints have rank two even at \(p=\pm q\). The incidence
	locus is therefore smooth, and the first projection recovers \([N]\).

	At the frame \((N,0),(0,N)\), a variation in the kernel of the first two
	cross product differentials has \(\delta c,\delta b\) parallel to \(N\).
	Orthogonality gives \(N\cdot(\delta b+\delta c)=0\), so a frame rotation
	makes both zero. The third differential then gives
	\(N\times(\delta d-\delta a)=0\), hence \(\delta d=\delta a\) by unit length.
	Differentiated horizontality now gives precisely the linearized conditions
	\(N\perp p,q\). Thus the common kernel is \(T\mathcal Z\).

	Every such plane is tangent to a cylinder
	\begin{equation}\label{eq:cylinders}
		c_{u,z}(x,y)=[uJ(x),uJ(x+y),z],\qquad 0\leq y\leq\pi/2.
	\end{equation}
	Indeed \(N=uju^{-1}\), \(p\times q=N\sin(2y)\), and the coordinate vectors
	\(e_1,e_2\) are \((N,N),(0,N)\). At either end one may choose any \(N\perp p\).
	From a lift \((u_0,v_0,1,1)\) the product geodesic
	\begin{equation*}
		(e^{t a_1N}u_0,e^{t a_2N}v_0,e^{-t(a_1+a_2)N},1)
	\end{equation*}
	is horizontal and projects to a straight line of velocity
	\((2a_1+a_2,a_2-a_1)\) in \((x,y)\), extending the cylinder past its ends.
	These velocities fill \(\R^2\), so \(\nabla_{e_i}e_j=0\) by polarization.
	Thus \(E_r=0\) since \(C_r\) preserves the plane. The Hessian of the
	right side of \eqref{eq:squares} is positive on unit normal vectors by the
	kernel computation. Compactness gives a lower bound independent of \(r\).
\end{proof}

\section{Second variation}\label{sec:variation}

For tensors restricted to \eqref{eq:cylinders} write
\begin{equation*}
	\mathcal L T=\partial_{xy}T_{12}-\tfrac12(\partial_{yy}T_{11}+\partial_{xx}T_{22}),
	\qquad \dot T=\partial_\varphi T.
\end{equation*}
\begin{lemma}\label{lem:variation}
	Let \(H,Q\) be fixed smooth symmetric tensors annihilating \(V\). On each cylinder
	write \(S=c_{u,z}^*H\), suppress the pullback of \(Q\), and suppose
	\begin{equation}\label{eq:codazzi}
		\partial_yS_{11}=\partial_xS_{12},\qquad \partial_yS_{12}=\partial_xS_{22},
	\end{equation}
	\begin{equation}\label{eq:gain}
		4\mathcal L Q-\det\dot S\geq\gamma>0.
	\end{equation}
	For sufficiently small fixed \(r>0\) and then sufficiently small \(s\ne0\),
	\(g_{r,s}=g_r+sH+s^2r^{-2}Q\) has positive sectional curvature.
\end{lemma}
\begin{proof}
	Replace \(g_r\) in the numerator \(E_r\) by \(g_{r,s}\), keeping \(C_r\) fixed,
	and call the result \(\Phi(\Pi,s)\). Put \(A_r=\partial_s\Phi(\cdot,0)\).
	We claim that on \(\mathcal Z\), uniformly as \(r\downarrow0\),
	\begin{equation}\label{eq:three}
		A_r=0,\qquad |dA_r|=O(1),\qquad
		\tfrac12\partial_s^2\Phi(\cdot,0)\geq 9\gamma/(4r^2)-O(1).
	\end{equation}

	To complete \(x,y,\varphi\) to local coordinates, multiply the first two
	entries in \eqref{eq:cylinders} on the right by \(e^{k\ell_1},e^{k\ell_2}\),
	respectively. The two longitudes \(x,x+y\) and the two latitudes
	\(\ell_1,\ell_2\) remain independent at both ends. For first-kind Christoffel
	covectors \(\Gamma_{ij}\) the curvature formula is
	\begin{equation}\label{eq:curvature}
		\begin{aligned}
		R_{ijkl}={}&\partial_i\Gamma_{jk,l}-\partial_j\Gamma_{ik,l}\\
		&+\langle\Gamma_{ik},\Gamma_{jl}\rangle_{g^{-1}}
		-\langle\Gamma_{jk},\Gamma_{il}\rangle_{g^{-1}}.
		\end{aligned}
	\end{equation}
	For \(i,j\leq2\) on the cylinder, \(\Gamma_{ij}(g_r)=0\) and
	\(\Gamma_{ij,V}(H)=-\dot S_{ij}/2\). In \(R_{1221}\) the linear coefficient
	is \(\mathcal L S=0\) by \eqref{eq:codazzi}. By \eqref{eq:inverse}, the coefficient
	of \(s^2\) is
	\begin{equation*}
		r^{-2}\mathcal L Q+\frac{\dot S_{12}^2-\dot S_{11}\dot S_{22}}{4r^2}+O(1).
	\end{equation*}
	Only the first variations of the two symbols enter their products.
	The change from the split basis to \(e_1,e_2\) has determinant one,
	whereas \(C_r\) has matrix
	\(\left(\begin{smallmatrix}2&1\\1&2\end{smallmatrix}\right)\)
	in the split basis. Thus \(\Phi(\Pi,s)=9R_{1221}(g_{r,s})\) on \(\mathcal Z\).

	For the mixed derivative, rank-one inversion in \eqref{eq:inverse} gives
	\begin{equation*}
		g_r(V,\cdot)=\frac{r^2g_\infty(V,\cdot)}{r^2+g_\infty(V,V)},\qquad
		g_r(V,V)=r^2-\frac{r^4}{r^2+g_\infty(V,V)}.
	\end{equation*}
	Since \(V=\partial_\varphi\) is Killing for \(g_r\), the background
	symbols satisfy, with all derivatives,
	\begin{equation*}
		\Gamma_{ab,V}=O(r^2),\quad \Gamma_{aV}=O(r^2),\quad
		\Gamma_{aV,V}=\tfrac12\partial_a g_r(V,V)=O(r^4).
	\end{equation*}
	In differentiating \eqref{eq:curvature} at \(s=0\), the inverse metric varies
	by \(-g_\infty^{-1}Hg_\infty^{-1}\). Each \(r^{-2}\) meets a background symbol
	with last index \(V\), so the lowered curvature variation \(R'\) is bounded in \(C^1\).
	Raising the last index gives \(\Gamma^\ell_{aV}(g_r)=O(r^2)\), since
	the singular term in \eqref{eq:inverse} contributes only
	\(r^{-2}\Gamma_{aV,V}V=O(r^2)\). On the cylinder, for \(i,j,k\leq2\),
	\begin{equation*}
		\begin{aligned}
		R'_{ijkV}={}&-\tfrac12\partial_\varphi(\partial_i S_{jk}-\partial_j S_{ik})\\
		&+\Gamma_{ik,\ell}(H)\Gamma^\ell_{jV}(g_r)
		-\Gamma_{jk,\ell}(H)\Gamma^\ell_{iV}(g_r).
		\end{aligned}
	\end{equation*}
	The first term vanishes by \eqref{eq:codazzi}, so \(R'_{ijkV}=O(r^2)\).
	On \(\mathcal Z\), \(\nu(\xi)=\nu(\eta)=0\). Thus only differentiation of
	the arguments of \(R'\) can introduce a singular term in \(dA_r\).
	It replaces one argument by a multiple of \(r^{-2}V\), with the other
	three tangent to the cylinder. The curvature symmetries and the
	last estimate give \(|dA_r|=O(1)\), proving \eqref{eq:three}.

	Now minimize over normal disks as in Fang--Wu \cite[(3)]{FW}. At the center
	let \(D\) be the normal Hessian of \(E_r\) and \(a=d_\perp A_r\).
	For fixed \(r\) the implicit function theorem gives the minimizing displacement
	\(-sD^{-1}a+O_r(s^2)\), hence the minimum
	\begin{equation*}
		\tfrac{s^2}{2}\big(\partial_s^2\Phi(\Pi,0)-\langle a,D^{-1}a\rangle\big)+O_r(|s|^3).
	\end{equation*}
	By \autoref{lem:zeros} and \eqref{eq:three} the loss is bounded, so fix \(r\)
	small enough for the coefficient to be positive. Compactness gives strict
	convexity on uniform disks and a uniform remainder for this \(r\). Outside
	the tube \(E_r\) has a positive minimum. Small nonzero \(s\) now suffices.
\end{proof}

\section{The perturbation}\label{sec:mode}
\noindent\emph{A nonvanishing mean.}
For \(w\in S^3\), write \(v=w^{-1}jw\) and set
\begin{equation*}
	U(w)=(v_j-\ii v_k)^2(1+\ii v_i^2).
\end{equation*}
It is invariant under \(w\mapsto J(t)w\), and \(U(wI(\beta))=e^{4\ii\beta}U(w)\). On each cylinder
define real functions \(F,G\) and their normalized means \(a,b\) by
\begin{equation*}
	F+\ii G=\frac{z^2}{2\ii}U(uJ(x)),\qquad a=\langle F\rangle_x,\quad b=\langle G\rangle_x.
\end{equation*}
We average over \(x\in\R/\pi\mathbb Z\) since \(U(-w)=U(w)\).
Here \(v_j=t=j\cdot N\) and \((v_i,v_k)\) rotates uniformly. Thus
\(\langle v_k^2\rangle_x=(1-t^2)/2\) and
\(\langle v_i^2v_k^2\rangle_x=(1-t^2)^2/8\), giving
\begin{equation*}
	\dot a+\ii\dot b
	=z^2\left(\frac{3t^2-1}{2}+\ii\,\frac{(1-t^2)(5t^2-1)}{8}\right).
\end{equation*}
The polynomials have no common zero, so \(\dot a^2+\dot b^2\geq 2c\) for some \(c>0\).

\smallskip
\noindent\emph{The two corrections.}
Let \(\mathcal I\) take a mean-zero function of \(x\) to its mean-zero periodic primitive.
Choose \(d>0\) with \(\cos(4y)>1/2\) on both collars \(|t|=|y-e|\leq d\),
\(e=0,\pi/2\). Take \(0\leq\chi\leq1\) smooth in \(y\), zero on the collars and one
where \(\cos(4y)\leq1/2\).

For \(M>1\) put \(\alpha=de^{-M}\). On each collar set
\(h=t\psi(M^{-1}\log(|t|/d))\), \(t=y-e\), with \(\psi\) smooth, one below
\(-1\) and zero above \(0\). Thus \(h=t\) near zero and extends smoothly by
zero outside. On \(\alpha\leq |t|\leq d\) we have
\(t h''=\psi'/M+\psi''/M^2\), so everywhere
\begin{equation}\label{eq:cutoff}
	(\alpha+|h|)|h''|\leq C_0/M.
\end{equation}

Prescribe the longitudinal entries by
\begin{equation}\label{eq:prescription}
	\begin{aligned}
		S_{11}&=\alpha F+h\,\partial_x G,& Q_{11}&=-\tfrac{c}{16}\sin^2(2y),\\
		S_{12}&=b+h'(G-b),& Q_{12}&=0,\\
		S_{22}&=-\chi a/\alpha+h''\mathcal I(G-b),&
		Q_{22}&=\tfrac12\chi\dot a\,\mathcal I^2(\dot F-\dot a).
	\end{aligned}
\end{equation}
The common values in \eqref{eq:codazzi} are \(h'\partial_xG\) and
\(h''(G-b)\), respectively. Since \(\partial_x^2\mathcal I^2\) is the identity
on mean-zero functions,
\begin{equation*}
	4\mathcal L Q=c\cos(4y)-\chi\dot a(\dot F-\dot a).
\end{equation*}
Off the collars \(h=0\), so
\begin{equation*}
	4\mathcal L Q-\det\dot S=\dot b^2+\chi\dot a^2+c\cos(4y)\geq c/2.
\end{equation*}
Here \(\chi=1\) if \(\cos(4y)\leq 1/2\). On the collars \(\chi=0\), giving
\begin{equation*}
	c\cos(4y)+\big(\dot b+h'(\dot G-\dot b)\big)^2
	-(\alpha\dot F+h\,\partial_x\dot G)h''\mathcal I(\dot G-\dot b).
\end{equation*}
By \eqref{eq:cutoff} the last term is \(O(M^{-1})\). Fix \(M\) large for \eqref{eq:gain} with \(\gamma=c/4\).

\begin{proof}[Proof of \autoref{prop:input}]
	Write
	\(d\pi(Z)=(X_1,X_2)\) and set
	\begin{equation*}
		\begin{gathered}
		W_1=p\times X_1,\qquad W_2=q\times X_2-p\times X_1,\\
		\zeta_a(W)=\tfrac12\big((q_a^{-1}Wq_a)_j-\ii(q_a^{-1}Wq_a)_k\big).
		\end{gathered}
	\end{equation*}
	For the representatives in \eqref{eq:cylinders}, \(W_a(e_b)=2\delta_{ab}N\)
	and \(\zeta_a(2N)=1\).
	For \(0<y=\tfrac12\arccos(p\cdot q)<\pi/2\), define
	\begin{equation*}
		\xi_0=\frac{h(y)}{\sin(2y)}(p\times q),\qquad
		K_0=\frac{z^2}{2\ii}U(q_1),\qquad K_1=\frac{z^2}{2\ii}dU_{q_1}(\xi_0 q_1).
	\end{equation*}
	Near either end \(h/\sin(2y)=\pm t/\sin(2t)\) is analytic in \(t^2\), hence smooth
	in \(p\cdot q=\pm\cos(2t)\). On the cylinder
	\(K_0=F+\ii G\) and \(K_1=h\partial_x K_0\).

	Under \eqref{eq:gauge}, \(\zeta_1,\zeta_2\) gain factors \(e^{2\ii\sigma},e^{2\ii\tau}\).
	Both \(K_0,K_1\) gain \(e^{-2\ii(\sigma+\tau)}\) by equivariance of \(U\) and its
	left derivatives. These factors cancel in the quadratic forms
	\begin{align*}
		H_0(Z,Z)&=\alpha\operatorname{Re}\big(K_0\zeta_1(W_1)\zeta_2(W_1)\big)
		+\operatorname{Im}\big(K_1\zeta_1(W_1)\zeta_2(W_1)\big)\\
		&\quad+2\operatorname{Im}\big(K_0\zeta_1(W_1)\zeta_2(W_2)\big),\\
		Q_0(Z,Z)&=-\tfrac{c}{64}|p\times q|^2|X_1|^2.
	\end{align*}
	Their entries \((\alpha F+h\partial_xG,G,0)\) and \((Q_{11},0,0)\) agree with
	\eqref{eq:prescription} near both ends, where \(h'=1\), \(h''=\chi=0\).

	In the interior take \(N=(p\times q)/|p\times q|\) and choose \(u\) conjugating
	\((-i,j)\) to \((p,N)\). Write \(q_1=uI(\sigma)\), \(q_2=uJ(y)I(\tau)\).
	By \eqref{eq:gauge} the point is \(c_{u,z'}(0,y)\) with
	\(z'=e^{\ii(3\sigma+\tau)}z\). Replacing \(u\) by \(-u\) adds \(\pi\) to both
	angles and leaves \(z'\) and all entries unchanged.

	The forms \(\lambda_a(Z)=N\cdot W_a/2\) satisfy \(\lambda_a(e_b)=\delta_{ab}\).
	Use them to add to \(H_0,Q_0\) the differences between \eqref{eq:prescription}
	and their current matrices at \((0,y)\). The differences vanish for
	\(|y-e|<\alpha\), so the corrections extend smoothly by zero at both ends.
	The prescription holds at every \(x\) since \(u\mapsto uJ(x)\) translates the
	angular argument and translation commutes with averaging and \(\mathcal I\).

	The resulting \(H,Q\) annihilate \(V\). Under \(L_t\) all spatial vectors rotate by
	\(\Ad_{J(t)}\), the representatives by left multiplication and \(z\) stays fixed.
	Thus \(\zeta_a(W_b),K_0,K_1,\lambda_a\) and the corrections are invariant.
	\autoref{lem:variation} proves the proposition.
\end{proof}

\section*{Disclosure of AI use}

We used ChatGPT to help with calculations and to edit the English text.
We take full responsibility for the mathematical content.

\printbibliography

\end{document}